\documentclass{amsart}

\makeatletter
\@namedef{subjclassname@2020}{%
  \textup{2020} Mathematics Subject Classification}
 
\makeatother 

\usepackage{amsthm,amssymb,amsfonts,latexsym,mathtools,thmtools,amsmath,lscape}
\usepackage[T1]{fontenc}
\usepackage{tikz-cd} 
\usepackage{enumitem} 
\usepackage{longtable}
\usepackage{mathrsfs} 
\usepackage{array}
\usepackage{multirow}
\usepackage{hyperref} 
\usepackage[all]{xy}
\usepackage{booktabs}
\hypersetup{
    colorlinks=true,
    linkcolor=blue,
    filecolor=blue,      
    urlcolor=blue,
    linktocpage=true
}

\newtheorem{theorem}{Theorem}[section]
\newtheorem{lemma}[theorem]{Lemma}
\newtheorem{proposition}[theorem]{Proposition}

\theoremstyle{definition}
\newtheorem{definition}[theorem]{Definition}
\newtheorem{corollary}[theorem]{Corollary}
\newtheorem{remark}[theorem]{Remark}

\newtheorem{example}[theorem]{Example}

\theoremstyle{remark}

\numberwithin{equation}{section}
\begin{document}

\title[Transfer of Differential Smoothness to Skew PBW Extensions]{Transfer of Differential Smoothness to Skew PBW Extensions}

\author{Andr\'es Rubiano}
\address{Universidad Distrital Francisco Jos\'e de Caldas}
\curraddr{Campus Universitario}
\email{aarubianos@udistrital.edu.co} 

\author{Armando Reyes}
\address{Universidad Nacional de Colombia - Sede Bogot\'a}
\curraddr{Campus Universitario}
\email{mareyesv@unal.edu.co}

\thanks{The second author was supported by Faculty of Science, Universidad Nacional de Colombia - Sede Bogot\'a, Colombia [grant number 65488].}



\date{}

\dedicatory{Dedicated to Professor Oswaldo Lezama on the Occasion of His 70th Birthday}

\begin{abstract} 

Motivated by Brzezi{\'n}ski and Lomp's paper \cite{BrzezinskiLomp2018} where they proved that, under some natural assumptions, the skew polynomial rings of automorphism type introduced by Ore \cite{Ore1933} over differentially smooth algebras are differentially smooth, we establish a filtered lifting principle to assert the differential smoothness of the skew Poincar\'e-Birkhoff-Witt extensions introduced by Gallego and Lezama \cite{GallegoLezama2010}. More precisely, starting with a connected integrable calculus on the coefficient ring and finitely generated projective right modules of forms, we prove that a differential PBW deformation of a suitable quasi-commutative model remains connected and integrable. We also construct non-diagonal calculi on these extensions defined by Lie actions, compatible pre-Lie products and scalar cocycles. Applications include noncommutative extensions over polynomial rings, mixed Ore extensions, examples of bi-quadratic and diffusion families, and an explicit calculus on the enveloping algebra of the Heisenberg Lie algebra.

\end{abstract}

\maketitle


\section{Introduction}

Ore \cite{Ore1933} introduced a class of noncommutative polynomial rings that has become one of the most fundamental and useful constructions in ring theory and noncommutative algebra. Given an associative unital ring $R$, an endomorphism $\sigma$ of $R$, and a $\sigma$-derivation $\delta$ on $R$, the \emph{Ore extension} (also known as \emph{skew polynomial ring}), $R[x;\sigma,\delta]$ is obtained by adjoining an indeterminate $x$ subject to the relation
\[
xr=\sigma(r)x+\delta(r), \quad {\rm for\ every}\ r\in R.
\]
A considerable literature has been devoted to the ring-theoretic, homological, and geometric properties of Ore extensions, as well as to their applications (for more details, see \cite{BrownGoodearl2002, BuesoTorrecillasVerschoren2003, Fajardoetal2020, Fajardoetal2024, GoodearlLetzter1994, GoodearlWarfield2004, McConnellRobson2001, Li2002, Rosenberg1995, SeilerBook2010} and the references therein).

Bell and Goodearl \cite{BellGoodearl1988} introduced \emph{Poincar\'e-Birkhoff-Witt} (\emph{PBW} for short) \emph{extensions} in order to encompass several families of generalized operator rings, including enveloping algebras of finite-dimensional Lie algebras, Weyl algebras, differential operators over Lie algebras, twisted or smash product differential operator rings, and universal enveloping rings \cite[Section 5]{BellGoodearl1988}. Algebraic properties of PBW extensions have been investigated by different authors \cite{AkalanMarubayashi2016, Giesbrechtetal2002, Giesbrechtetal2014, Goodearl1990, MarubayashiZhang1996, Matczuk1988, SeilerBook2010, Tumwesigyeetal2020}.

In order to generalize both injective Ore extensions and PBW extensions, Gallego and Lezama \cite{GallegoLezama2010} introduced the notion of \emph{skew PBW} (\emph{SPBW}) \emph{extension}. These objects also include important examples of noncommutative rings such as \emph{3-dimensional skew polynomial algebras} \cite{BellSmith1990}, \emph{diffusion algebras} \cite{IsaevPyatovRittenberg2001, PyatovTwarock2002}, \emph{ambiskew polynomial rings} \cite{Jordan2000, JordanWells1996}, \emph{solvable polynomial rings} \cite{KandryWeispfenning1990}, \emph{almost normalizing extensions} \cite{McConnellRobson2001}, and \emph{skew bi-quadratic algebras with PBW basis} \cite{Bavula2023}. They are closely related to other classes of algebras with PBW type bases that appear in the literature \cite{Apel1988, Bavula2020, BuesoTorrecillasVerschoren2003, GomezTorrecillas2014, Levandovskyy2005, Li2002, McConnellRobson2001, Rosenberg1995, SeilerBook2010}.

The present paper is concerned with the notion of \emph{differential smoothness} introduced by Brzezi{\'n}ski and Sitarz \cite{BrzezinskiSitarz2017}. This concept arises naturally within noncommutative differential geometry, where one studies differential graded algebras $\Omega A=\bigoplus_{n\geq 0}\Omega^n A$ over a $\Bbbk$-algebra $A$ ($\Bbbk$ a field) together with connection-like structures on modules. The theory of noncommutative connections is well established \cite{Connes1994, Giachettaetal2005}. In this framework, a {\em connection} on a left $A$-module $M$ is a linear map $\nabla^0:M\to \Omega^1A\otimes_A M$ satisfying the Leibniz rule
\[
\nabla^0(am)=da\otimes_A m+a\nabla^0(m),
\]
for all $a\in A$ and $m\in M$. As Brzezi{\'n}ski noted, this provides a natural extension of the classical notion of connection to the noncommutative setting \cite[p. 557]{Brzezinski2008}.

Motivated by the adjunction between tensor and hom functors and by the behaviour of dual modules, Brzezi{\'n}ski \cite{Brzezinski2008} introduced \emph{hom-connections}, also called \emph{divergences}. These objects arise naturally from strong connections in noncommutative principal bundles and from bimodule connections in the sense of Cuntz and Quillen \cite{CuntzQuillen1995}; they also admit higher-form extensions and curvature theory, leading to chain complexes associated with flat hom-connections \cite{BeggsBrzezinski2005, Brzezinski2008, Brzezinski2011}. Later, Brzezi{\'n}ski, El Kaoutit and Lomp \cite{BrzezinskiElKaoutitLomp2010} constructed differential calculi admitting hom-connections by means of twisted multi-derivations, first in the free case and later, in a more geometric direction, in the finitely generated projective setting \cite{Brzezinski2011}.

Note that a closely related theme is the \emph{smoothness of algebras}. In the commutative setting, the origins of algebraic smoothness go back at least to Grothendieck's EGA \cite{Grothendieck1964}; in the noncommutative setting, formal smoothness was studied by Schelter \cite{Schelter1986} and further developed by Cuntz and Quillen under the name of quasi-freeness \cite{CuntzQuillen1995}. Other homological versions of smoothness were later considered by Stafford and Zhang \cite{StaffordZhang1994} and by Van den Bergh \cite{VandenBergh1998}.

Differential smoothness, as introduced in \cite{BrzezinskiSitarz2017}, is of a different nature. It is based on the existence of a differential calculus of prescribed dimension admitting a noncommutative analogue of the Hodge operator, or equivalently, an isomorphism between complexes of differential and integral forms; this provides a version of Poincar\'e duality in the noncommutative setting. As explained by Brzezi{\'n}ski and Sitarz, the idea is rooted in the fact that a classical smooth orientable manifold carries not only the de Rham complex of differential forms but also the complex of integral forms, isomorphic to it \cite[Section 4.5]{Manin1997}. In this way, the de Rham differential may be interpreted as a left connection, while the boundary operator on integral forms plays the role of a right connection \cite[p. 413]{BrzezinskiSitarz2017}.

The property of differential smoothness has been verified for a wide range of algebras, including the quantum two- and three-spheres, the disc, the plane, the noncommutative torus, coordinate algebras of $SU_q(2)$, the noncommutative pillow algebra, quantum cones, quantum polynomial algebras, Hopf algebra domains of Gelfand-Kirillov dimension two that are not PI, several families of Ore extensions, some 3-dimensional skew polynomial algebras, diffusion algebras in three generators, and deformations of classical orbifolds such as pillow orbifolds, singular cones, and lens spaces (e.g. \cite{Brzezinski2015, Brzezinski2016, BrzezinskiElKaoutitLomp2010, BrzezinskiLomp2018, BrzezinskiSitarz2017, DuboisVioletteKernerMadore1990, Karacuha2015, KaracuhaLomp2014, ReyesSarmiento2022}). 

Given the sustained interest in the differential smoothness of noncommutative algebras, and taking into account the ring-theoretic and geometric properties of {\em SPBW extensions} studied in \cite{AbdiTalebi2023, Artamonov2015, GomezTorrecillas2014, Fajardoetal2020, Hamidizadehetal2020, HashemiKhalilnezhadAlhevaz2017, HigueraReyes2023, LezamaGomez2019, NinoRamirezReyes2020, ReyesRodriguez2021, ReyesSuarez2020, SuarezReyesSuarez2023}, the main purpose of this article is to show that differential smoothness can be transferred from a base ring $R$ to a suitable SPBW extension over it; we formulate and prove a lifting principle for differential smoothness (Theorem \ref{filtered-lifting}). Since SPBW extensions generalize families of noncommutative rings for which differential smoothness has been investigated \cite{ReyesSarmiento2022, RubianoReyes2024DSBiquadraticAlgebras, RubianoReyes2024DSDoubleOreExtensions}, the present work may be viewed as a continuation of the study of the smooth geometry of SPBW extensions from the perspective of Brzezi{\'n}ski and Sitarz, and in fact, of the noncommutative geometry of these objects \cite{ChaconReyes2024, Lezama2020, Lezama2021, LezamaGomez2019, LezamaLatorre2017, NinoReyes2024, ReyesSuarez2016, SuarezReyesSuarez2023} and others.

The paper is organized as follows. Section \ref{sec2} contains the definitions and preliminaries on SPBW extensions and differential smoothness. Section \ref{lifting} presents the lifting results, their proofs, and applications, including the explicit multivariable conditions and the non-diagonal examples. In detail, Theorem \ref{filtered-lifting} transfers a connected integrable calculus from the coefficient ring to an SPBW extension whose algebra of forms satisfies an explicit differential PBW condition. The proof uses a filtered comparison of right duals, rather than an unqualified identification of associated graded \texttt{Hom} modules. Lemma \ref{growth} treats the growth equality separately. Theorems \ref{mixed-ore} and \ref{explicit-multivariable} give constructions with nonzero coefficient derivations, and Theorem \ref{Tprelie-lifting} allows non-diagonal commutation between generators and one-forms through a Lie action and a compatible pre-Lie product. Note that these constructions use the skew polynomial calculus of Brzezi{\'n}ski and Lomp \cite[Theorem 4.1]{BrzezinskiLomp2018} and the pre-Lie calculus of Majid and Tao \cite[Proposition 4.4]{MajidTao2016} as antecedents. The applications recover specified subfamilies from our studies of SPBW extensions over polynomial rings \cite{RubianoReyes2024DSSPBWKt,RubianoReyes2024DSSPBWNote}, bi-quadratic algebras \cite{RubianoReyes2024DSBiquadraticAlgebras,RubianoReyes2025BAG}, and diffusion algebras \cite{RubianoReyes2025DIF}. We conclude in Section \ref{Futurework} with some directions for further study.

Throughout the paper, the term ring means an associative ring with identity, not necessarily commutative. We write $\mathbb{N}$ for the set of natural numbers including zero, and $K$ and $\Bbbk$ denote a commutative ring with identity and a field, respectively. Unless otherwise stated, the algebras and differential calculi considered below are over a field $\Bbbk$ of characteristic zero. ${\rm Aut}(R)$ stands for the group of automorphisms of a ring $R$.

\section{Definitions and preliminaries}\label{sec2}

\subsection{Skew Poincar\'e-Birkhoff-Witt extensions}\label{SPBWdefinitionspreliminaries}

\begin{definition}[{\cite[Definition 1]{GallegoLezama2010}}]\label{defpbwextension}
Let $R$ and $A$ be rings. We say that $A$ is an {\it SPBW extension} over $R$ if the following conditions hold:
\begin{enumerate}
\item[\rm (i)] $R$ is a subring of $A$ and both rings have the same identity. 

\item[\rm (ii)] There exist $x_1,\ldots,x_n\in A \setminus R$ such that $A$ is a free left $R$-module with basis
\[
\text{Mon}(A):=\left\{x^\alpha=x_1^{\alpha_1}\cdots x_n^{\alpha_n}\mid \alpha=(\alpha_1,\ldots,\alpha_n)\in\mathbb N^n\right\}.
\]

\item[\rm (iii)] For each $1\le i\le n$ and every $r\in R\setminus\{0\}$, there exists $c_{i,r}\in R\setminus\{0\}$ such that $x_ir-c_{i,r}x_i\in R$. 

\item[\rm (iv)] For all $1\le i,j\le n$, there exists $d_{i,j}\in R\setminus\{0\}$ such that
\[
x_jx_i-d_{i,j}x_ix_j\in R+Rx_1+\cdots+Rx_n.
\]
Equivalently, there exist elements $r_0^{(i,j)},r_1^{(i,j)},\ldots,r_n^{(i,j)}\in R$ satisfying 
\begin{equation}\label{relSPBW}
x_jx_i-d_{i,j}x_ix_j=r_0^{(i,j)}+\sum_{k=1}^n r_k^{(i,j)}x_k.
\end{equation}
\end{enumerate}
\end{definition}

We write $A=\sigma(R)\langle x_1,\ldots,x_n\rangle$ for an SPBW extension over $R$, and call $R$ the {\em coefficient ring}. Since $\text{Mon}(A)$ is a left $R$-basis, the elements $c_{i,r}$ and $d_{i,j}$ are uniquely determined. Every nonzero $f\in A$ has a unique finite expansion
\[
f=\sum_{\alpha\in\mathbb N^n}r_\alpha x^\alpha,\quad {\rm with} \ r_\alpha\in R.
\]
If $X=x^\alpha\in\text{Mon}(A)$, we set ${\rm exp}(X):=\alpha$ and $\deg(X):=|\alpha|$, and define $\deg(f) := \max \{|\alpha|\mid r_\alpha\neq 0\}$ \cite[Remark 2 and Definition 6]{GallegoLezama2010}.

Due to \cite[Proposition 3]{GallegoLezama2010}, if $A=\sigma(R)\langle x_1,\ldots,x_n\rangle$ is an SPBW extension, then for each $i$ there exist an injective endomorphism $\sigma_i:R\to R$ and a $\sigma_i$-derivation $\delta_i:R\to R$ such that $x_ir=\sigma_i(r)x_i+\delta_i(r),\ r\in R$. We denote $\Sigma:=\left\{\sigma_1,\ldots,\sigma_n\right\}$ and $\Delta:=\{\delta_1,\ldots,\delta_n\}$, and call $(\Sigma,\Delta)$ the {\em associated system of endomorphisms and $\Sigma$-derivations}. For $\alpha=(\alpha_1,\ldots,\alpha_n)\in\mathbb N^n$, we write $\sigma^\alpha:=\sigma_1^{\alpha_1}\circ\cdots\circ\sigma_n^{\alpha_n}$ and $\delta^\alpha:=\delta_1^{\alpha_1}\circ\cdots\circ\delta_n^{\alpha_n}$. 

\begin{definition}[{\cite[Definition 4]{GallegoLezama2010}}, {\cite[Definition 2.3(ii)]{LezamaAcostaReyes2015}}]\label{quasicommutativebijective}
Let $A$ be an SPBW extension of $R$.
\begin{enumerate}
\item[\rm (i)] $A$ is {\em quasi-commutative} if $x_ir=c_{i,r}x_i$ and $x_jx_i=d_{i,j}x_ix_j$ for $r\in R\setminus\{0\}$ and suitable nonzero elements $c_{i,r},d_{i,j}\in R$.

\item[\rm (ii)] $A$ is {\em bijective} if each $\sigma_i$ is bijective and each $d_{i,j}$ is invertible for $1\le i<j\le n$.

\item[\rm (iii)] $A$ is of {\em derivation type} if $\sigma_i={\rm id}_R$ for all $i$, and of {\em endomorphism type} if $\delta_i=0$ for all $i$.

\item[\rm (iv)] $A$ is {\em semi-commutative} if it is quasi-commutative and $x_ir=rx_i$ for every $i$ and every $r\in R$.
\end{enumerate}
\end{definition}

\begin{remark}
SPBW extensions include iterated skew polynomial rings satisfying the required PBW commutation conditions, but need not admit an iterated Ore presentation \cite[Section 3]{LezamaReyes2014}. Universal enveloping algebras of finite-dimensional Lie algebras and certain $3$-dimensional skew polynomial algebras in the sense of Bell and Smith \cite{BellSmith1990} need not be realizable as iterated skew polynomial rings, but they are SPBW extensions. On the other hand, quasi-commutative SPBW extensions are isomorphic to iterated Ore extensions of endomorphism type \cite[Theorem 2.3]{LezamaReyes2014}.
\end{remark}

Let us recall some important examples of SPBW extensions.

\begin{example}\label{ExamplesSPBWextensionsDS}
\begin{enumerate}
\item[\rm (i)] The PBW extensions introduced by Bell and Goodearl \cite{BellGoodearl1988} form a subclass of SPBW extensions. In this case, $x_ir = rx_i + \delta_i(r)$ and $d_{i,j}=1$, and standard examples include enveloping algebras of finite-dimensional Lie algebras, differential operator rings, differential operators in the sense of Rinehart, and twisted or smash product differential operator rings \cite[p. 27]{BellGoodearl1988}.

\item[\rm (ii)] A {\em $3$-dimensional skew polynomial algebra} \cite{BellSmith1990} is a $\Bbbk$-algebra generated by $x,y,z$ with relations
\[
yz-\alpha zy=\lambda,\ zx-\beta xz=\mu,\quad {\rm and} \quad xy - \gamma yx=\nu,
\]
where $\lambda,\mu,\nu\in \Bbbk x+\Bbbk y+\Bbbk z+\Bbbk$ and $\alpha,\beta,\gamma\in\Bbbk^*$, such that
\[
\{x^iy^jz^k\mid i,j,k\ge 0\}
\]
is a $\Bbbk$-basis; the classification is organized into fifteen types \cite[Theorem C4.3.1]{Rosenberg1995} (see also \cite{RedmanPhDThesis1996, ReyesSuarez20173D}).

\item[\rm (iii)] {\em Diffusion algebras}, introduced by Isaev et al. \cite{IsaevPyatovRittenberg2001}, are quadratic algebras generated by $\{D_\alpha\mid \alpha\in I_N\}$, $I_N=\{1,\ldots,n\}$, with relations
\begin{equation}\label{PyatovTwarock2002(1)}
g_{\alpha\beta}D_\alpha D_\beta-g_{\beta\alpha}D_\beta D_\alpha=x_\beta D_\alpha-x_\alpha D_\beta,
 \  \alpha<\beta,
\end{equation}
where $g_{\alpha\beta}\in\mathbb R\setminus\{0\}$, $g_{\beta\alpha}\in\mathbb R$, and $x_\alpha,x_\beta\in\mathbb C$. They are called {\em diffusion algebras} if they admit the PBW basis
\begin{equation}\label{PyatovTwarock2002(2)}
D_{\alpha_1}^{k_1}D_{\alpha_2}^{k_2}\cdots D_{\alpha_n}^{k_n},
 \  k_j\in\mathbb N,\ \alpha_1>\alpha_2>\cdots>\alpha_n.
\end{equation}
When the reverse coefficients $g_{\beta\alpha}$ are also nonzero, this presentation, with the generators ordered decreasingly, gives a bijective SPBW extension of $\mathbb C$; the nonvanishing requirement is necessary for this identification \cite[Definition 1.1]{PyatovTwarock2002}.

\item[\rm (iv)] Bavula \cite[Section 1]{Bavula2023} introduced {\em skew bi-quadratic algebras}
\[
A = R[x_1,\ldots,x_n;\sigma,\delta,Q,\mathbb A,\mathbb B],
\]
defined by
\begin{align*}
x_ir = &\ \sigma_i(r)x_i+\delta_i(r), \label{Bavula2023(1)}\\
x_ix_j - q_{ij}x_jx_i = &\ \sum_{k=1}^n a_{ij,k}x_k+b_{ij}, \  j<i, 
\end{align*}
where $\sigma=(\sigma_1,\ldots,\sigma_n)$ is an $n$-tuple of commuting endomorphisms of $R$, $\delta=(\delta_1,\ldots,\delta_n)$ an $n$-tuple of $\sigma$-derivations, $Q=(q_{ij})\in L_n(Z(R))$, $\mathbb A=(a_{ij,k})$, and $\mathbb B=(b_{ij})\in L_n(R)$, where $L_n(R)$ denotes the lower triangular half-matrices $(a_{ij})_{j<i}$ with entries in $R$. If $\sigma_i={\rm id}_R$ and $\delta_i=0$ for all $i$, one obtains the corresponding {\em bi-quadratic algebra}. Those with a PBW basis, automorphic $\sigma_i$, and invertible $q_{ij}$ are bijective SPBW extensions; in particular, this applies to the corresponding bi-quadratic algebras with invertible leading coefficients.
\end{enumerate}
\end{example}

\subsection{Differential smoothness}\label{DefinitionsandpreliminariesDSA}

We follow \cite[Section 2]{BrzezinskiSitarz2017} (see also \cite{Brzezinski2008, Brzezinski2014}).

\begin{definition}[{\cite[Section 2.1]{BrzezinskiSitarz2017}}]
\begin{enumerate}
\item[\rm (i)] A {\em differential graded algebra} is a non-negatively graded algebra $\Omega=\bigoplus_{n\ge 0}\Omega^n$ with product $\wedge$ and a degree-one linear map $d:\Omega^\bullet\to\Omega^{\bullet+1}$ such that $d^2=0$ and
\[
d(\omega\wedge\eta)=d\omega\wedge\eta+(-1)^{|\omega|}\omega\wedge d\eta.
\]

\item[\rm (ii)] A differential graded algebra $(\Omega A,d)$ is a {\em calculus over} $A$ if $\Omega^0A=A$ and
\[
\Omega^nA=AdA\wedge\cdots\wedge dA, \  n\ge 1.
\]
It is {\em connected} if $\ker(d|_{\Omega^0A})=\Bbbk$.

\item[\rm (iii)] A calculus $(\Omega A,d)$ has {\em dimension} $n$ if $\Omega^nA\neq 0$ and $\Omega^mA=0$ for all $m>n$. It {\em admits a volume form} if $\Omega^nA\cong A$ as left and right $A$-modules.
\end{enumerate}
\end{definition}

If $\omega\in\Omega^nA$ is a free generator of $\Omega^nA$ as both a left and a right $A$-module, then $\omega$ is called a {\em volume form}. The associated right $A$-module isomorphism
\begin{equation}\label{BrzezinskiSitarz2017(2.1)}
\pi_\omega:\Omega^nA\to A, \  \pi_\omega(\omega a) = a,
\end{equation}
induces an algebra automorphism $\nu_\omega$ of $A$ given by
\begin{equation}\label{BrzezinskiSitarz2017(2.2)}
a\omega=\omega\nu_\omega(a).
\end{equation}

Given a differential calculus $(\Omega A,d)$, define
\[
\mathcal I_nA:={\rm Hom}_A(\Omega^nA,A).
\]
Each $\mathcal I_nA$ is an $A$-bimodule via
\[
(a\cdot\phi\cdot b)(\omega)=a\,\phi(b\omega),
 \  a,b\in A,\ \phi\in\mathcal I_nA,\ \omega\in\Omega^nA,
\]
and the direct sum $\mathcal IA=\bigoplus_n \mathcal I_nA$ is a right $\Omega A$-module with action
\begin{equation}\label{BrzezinskiSitarz2017(2.3)}
(\phi\cdot\omega)(\omega')=\phi(\omega\wedge\omega'),
\end{equation}
for $\phi\in\mathcal I_{n+m}A$, $\omega\in\Omega^nA$, and $\omega'\in\Omega^mA$.

\begin{definition}[{\cite[Definition 2.1]{Brzezinski2008}}]
A {\em divergence}, or {\em hom-connection}, on $A$ is a linear map $\nabla:\mathcal I_1A\to A$ such that
\begin{equation}\label{BrzezinskiSitarz2017(2.4)}
\nabla(\phi\cdot a)=\nabla(\phi)a+\phi(da),
\end{equation}
for all $\phi\in\mathcal I_1A$ and $a\in A$.
\end{definition}

Such a map extends to maps
\[
\nabla_n:\mathcal I_{n+1}A\to\mathcal I_nA
\]
defined by
\begin{equation}\label{BrzezinskiSitarz2017(2.5)}
\nabla_n(\phi)(\omega)=\nabla(\phi\cdot\omega)+(-1)^{n+1}\phi(d\omega),
\end{equation}
for $\phi\in\mathcal I_{n+1}A$ and $\omega\in\Omega^nA$. The composition
\[
F=\nabla_0\circ\nabla_1:{\rm Hom}_A(\Omega^2A,A)\to A
\]
is the {\em curvature} of $\nabla$ \cite[Definition 3.4]{Brzezinski2008}; if $F=0$, then $\nabla$ is {\em flat} and $(\mathcal IA,\nabla)$ becomes the {\em complex of integral forms}. The corresponding cokernel map
\[
\Lambda:A\to {\rm Coker}\,\nabla=A/{\rm Im}\,\nabla
\]
is called the {\em integral} on $A$.

For a left $A$-module $X$ and an automorphism $\nu$ of $A$, we write ${}^\nu X$ for the module $X$ with twisted left action $a\cdot x:=\nu(a)x$.

\begin{definition}[{\cite[Definition 2.1]{BrzezinskiSitarz2017}}]
An $n$-dimensional differential calculus $(\Omega A,d)$ is {\em integrable} if there exist a complex of integral forms $(\mathcal IA,\nabla)$, an automorphism $\nu$ of $A$, and $A$-bimodule isomorphisms
\[
\Theta_k:\Omega^kA\to {}^\nu\mathcal I_{n-k}A, \quad k=0,\ldots,n,
\]
such that the diagram
\[
\begin{tikzcd}[column sep=small]
A \arrow{r}{d} \arrow{d}{\Theta_0} & \Omega^{1} A \arrow{d}{\Theta_1} \arrow{r}{d} & \Omega^2 A  \arrow{d}{\Theta_2} \arrow{r}{d} & \dotsb \arrow{r}{d} & \Omega^{n-1} A \arrow{d}{\Theta_{n-1}} \arrow{r}{d} & \Omega^n A  \arrow{d}{\Theta_n} \\
{}^{\nu} \mathcal{I}_n A \arrow[swap]{r}{\nabla_{n-1}} & {}^{\nu} \mathcal{I}_{n-1} A \arrow[swap]{r}{\nabla_{n-2}} & {}^{\nu} \mathcal{I}_{n-2} A \arrow[swap]{r}{\nabla_{n-3}} & \dotsb \arrow[swap]{r}{\nabla_{1}} & {}^{\nu} \mathcal{I}_{1} A \arrow[swap]{r}{\nabla} & {}^{\nu} A
\end{tikzcd}
\]
commutes. The form $\omega:=\Theta_n^{-1}(1)\in\Omega^nA$ is called an {\em integrating volume form}.
\end{definition}

The following result is the main criterion for proving integrability.

\begin{proposition}[{\cite[Theorem 2.2]{BrzezinskiSitarz2017}}]\label{integrableequiva}
Let $(\Omega A,d)$ be an $n$-dimensional differential calculus over $A$. The following are equivalent:
\begin{enumerate}
\item[\rm (1)] $(\Omega A,d)$ is integrable.

\item[\rm (2)] There exist an automorphism $\nu$ of $A$ and $A$-bimodule isomorphisms
\[
\Theta_k:\Omega^kA\to {}^\nu\mathcal I_{n-k}A, \quad k =0,\ldots,n,
\]
such that
\[
\Theta_{k+m}(\omega'\wedge\omega'')=(-1)^{(n-1)m}\Theta_k(\omega')\cdot\omega'',
\]
for all $\omega'\in\Omega^kA$ and $\omega''\in\Omega^mA$.

\item[\rm (3)] There exist an automorphism $\nu$ of $A$ and an $A$-bimodule map
\[
\vartheta:\Omega^nA\to {}^\nu A
\]
such that, for every $k=0,\ldots,n$, the maps
\[
\ell_\vartheta^k:\Omega^kA\to \mathcal I_{n-k}A, \quad \omega'\mapsto \vartheta\cdot\omega',
\]
are bijective.

\item[\rm (4)] $(\Omega A,d)$ admits a volume form $\omega$ such that for every $k=0,\ldots,n-1$, the maps
\[
\ell_{\pi_\omega}^k:\Omega^kA\to\mathcal I_{n-k}A, \  \omega'\mapsto \pi_\omega\cdot\omega',
\]
are bijective.
\end{enumerate}
\end{proposition}

A volume form $\omega\in\Omega^nA$ is an {\em integrating form} precisely when condition {\rm (4)} of Proposition \ref{integrableequiva} holds \cite[Remark 2.3]{BrzezinskiSitarz2017}.

The next criteria are useful for proving finite generation and projectivity of the modules of forms.

\begin{proposition}\label{BrzezinskiSitarz2017Lemmas2.6and2.7}
\begin{enumerate}
\item[\rm (1)] Let $(\Omega A,d)$ be an integrable $n$-dimensional calculus with integrating form $\omega$ \cite[Lemma 2.6]{BrzezinskiSitarz2017}. Then $\Omega^kA$ is a finitely generated projective right $A$-module provided that there exist finitely many forms $\omega_i\in\Omega^kA$ and $\overline{\omega}_i\in\Omega^{n-k}A$ such that
\[
\omega'=\sum_i \omega_i\,\pi_\omega(\overline{\omega}_i\wedge \omega')
\]
for every $\omega'\in\Omega^kA$.

\item[\rm (2)] \cite[Lemma 2.7]{BrzezinskiSitarz2017}
Let $(\Omega A,d)$ be an $n$-dimensional calculus admitting a volume form $\omega$. Assume that for every $k=1,\ldots,n-1$ there exist finitely many forms $\omega_i^k,\overline{\omega}_i^{\,k}\in\Omega^kA$ such that, for all $\omega'\in\Omega^kA$,
\[
\omega'=\sum_i \omega_i^k\,\pi_\omega(\overline{\omega}_i^{\,n-k}\wedge\omega')
=\sum_i \nu_\omega^{-1}\bigl(\pi_\omega(\omega'\wedge \omega_i^{\,n-k})\bigr)\overline{\omega}_i^{\,k}.
\]
Then $\omega$ is an integrating form, and each $\Omega^kA$ is finitely generated and projective both as a left and as a right $A$-module.
\end{enumerate}
\end{proposition}

To relate integrability to the algebra itself, Brzezi\'nski and Sitarz compare the dimension of the calculus with the {\em Gelfand-Kirillov dimension} \cite[p. 421]{BrzezinskiSitarz2017}. If $A$ is an affine $\Bbbk$-algebra generated by a finite-dimensional subspace $V$ containing $1$, then
\[
{\rm GKdim}(A)=\limsup_{n\to\infty}\frac{\log(\dim V^n)}{\log n},
\]
and this number is independent of the choice of $V$ \cite{GelfandKirillov1966, GelfandKirillov1966b}. For a detailed account, see \cite{KrauseLenagan2000}.

\begin{definition}[{\cite[Definition 2.4]{BrzezinskiSitarz2017}}]\label{BrzezinskiSitarz2017Definition2.4}
An affine algebra $A$ of integer Gelfand-Kirillov dimension $n$ is called {\em differentially smooth} if it admits an $n$-dimensional connected integrable differential calculus.
\end{definition}

A differentially smooth algebra carries a well-behaved differential structure together with a compatible notion of integration \cite[p. 2414]{BrzezinskiLomp2018}.

\begin{example}\label{Brzezinski2015DSOEbiquadratic}
Let $\sigma$ be an endomorphism of a ring $R$. An additive map $\delta:R\to R$ is a {\em $\sigma$-derivation} if $\delta(rs)=\sigma(r)\delta(s)+\delta(r)s$ for every $r, s\in R$. The associated {\em skew polynomial ring} $R[x;\sigma,\delta]$ is the free left $R$-module with basis $\{x^k\mid k\in\mathbb N\}$ and relation $xr=\sigma(r)x+\delta(r)$ for each $r\in R$. Brzezi\'nski \cite{Brzezinski2015} established sufficient conditions for the differential smoothness of algebras of the form $\Bbbk[t][x;\sigma_{q,r},\delta_{p(t)}]$, where $\sigma_{q,r}(t)=qt+r$ with $q\neq 0$, and
\begin{equation}\label{deltap}
\delta_{p(t)}(f(t))=\frac{f(\sigma_{q,r}(t))-f(t)}{\sigma_{q,r}(t)-t}\,p(t),
\end{equation}
for some $p(t)\in\Bbbk[t]$; when $q=1$ and $r=0$, it means $\delta_{p(t)}(f(t))=p(t)f\,\!^{\prime}(t)$. He proved that the maps
\begin{equation}\label{Brzezinski2015(3.4)}
\nu_t(t)=t,\quad \nu_t(x)=qx+p'(t), \  \nu_x(t)=\sigma_{q,r}^{-1}(t),\quad {\rm and} \quad \nu_x(x)=x
\end{equation}
extend simultaneously to algebra automorphisms precisely in the following cases \cite[Lemma 3.1]{Brzezinski2015}:
\begin{enumerate}
\item[\rm (a)] $q=1$, $r=0$, with no restriction on $p(t)$;
\item[\rm (b)] $q=1$, $r\neq 0$, and $p(t)=c\in\Bbbk$;
\item[\rm (c)] $q\neq 1$, and $p(t)=c\left(t+\frac{r}{q-1}\right)$ for some $c\in\Bbbk$.
\end{enumerate}
In each case one has $\nu_x\circ\nu_t=\nu_t\circ\nu_x$, and the algebra $\Bbbk[t][x;\sigma_{q,r},\delta_{p(t)}]$ is differentially smooth \cite[Proposition 3.3]{Brzezinski2015}. As a  consequence, the following algebras are differentially smooth:
\begin{itemize}
\item the polynomial algebra $\Bbbk[x_1,x_2]$;
\item the Weyl algebra $A_1(\Bbbk)=\Bbbk\{x_1,x_2\}/\langle x_1x_2-x_2x_1-1\rangle$;
\item the enveloping algebra
\[
U(\mathfrak n_2)=\Bbbk\{x_1,x_2\}/\langle x_2x_1-x_1x_2-x_1\rangle;
\]
\item the quantum plane $\mathcal O_q(\Bbbk)=\Bbbk\{x_1,x_2\}/\langle x_2x_1-qx_1x_2\rangle$, where $q\in\Bbbk\setminus\{0,1\}$.
\end{itemize}
\end{example}

Further examples of differentially smooth algebras in the SPBW setting include certain $3$-dimensional skew polynomial algebras and diffusion algebras \cite{ReyesSarmiento2022}.

\begin{remark}
Not every algebra is differentially smooth. For instance, the commutative algebra $A=\mathbb C[x,y]/\langle xy\rangle$ admits no one-dimensional connected integrable calculus, and hence it is not differentially smooth \cite[Example 2.5]{BrzezinskiSitarz2017}.
\end{remark}

\section{Lifting Differential Smoothness}\label{lifting}

Throughout this section, $\Bbbk$ is a field of characteristic zero. Let $R$ be an affine $\Bbbk$-algebra equipped with a connected integrable $m$-dimensional differential calculus $(\Omega R,d_R)$ and an integrating volume form $v$. We assume explicitly that every $\Omega^pR$ is a finitely generated projective right $R$-module. This finiteness assumption is additional to the definition of differential smoothness. All structural maps are $\Bbbk$-linear. We write $rv=v\nu_R(r)$ and $\pi_v(vr)=r$.

Our approach separates the existence of a differential calculus from its integrability. First, we describe an integrable graded model. We then prove that a differential PBW deformation of this model remains connected and integrable. Finally, we give explicit constructions with nonzero derivations and with linear terms involving a third generator. In particular, no diagonal form of the left action on one-forms is assumed in the general lifting result.

The case $R=\Bbbk$ and $m=0$ is included with $\Omega R=\Bbbk$ and $v=1$.

\subsection{The graded model}

Let $s_1,\dotsc,s_n$ be commuting degree-preserving automorphisms of $\Omega R$ such that $s_i d_R=d_Rs_i$, and write $\sigma_i := s_i|_R$. Fix $q_{ij}\in\Bbbk^\times$ for $1\leq i<j\leq n$. Consider the quasi-commutative SPBW extension $Q = \sigma(R)\langle y_1, \dotsc, y_n\rangle$ with relations given by
\[
y_i r = \sigma_i(r) y_i, \quad {\rm and} \quad y_jy_i = q_{ij}y_iy_j \quad(1\le  i < j \le n).
\]
The following proposition is obtained by iterating the one-variable construction of \cite[Theorem 4.1]{BrzezinskiLomp2018}. The explicit decomposition of the modules of forms is recorded here because it will be needed in the filtered-duality argument.

\begin{proposition}[Iterated skew polynomial calculus; cf. {\cite[Theorem 4.1]{BrzezinskiLomp2018}}]\label{graded-model}
There is a connected integrable $(m+n)$-dimensional calculus $(\overline\Omega,\overline d)$ over $Q$, generated by $\Omega R$, $y_1,\ldots,y_n$ and $\epsilon_1,\ldots,\epsilon_n$, with $\overline d|_{\Omega R}=d_R$, $\overline d(y_i)=\epsilon_i$, $\overline d(\epsilon_i)=0$, and the relations given by 
$$
\begin{aligned}
y_i\alpha&=s_i(\alpha)y_i,&
\epsilon_i\alpha&=(-1)^p s_i(\alpha)\epsilon_i
&& (\alpha\in\Omega^pR),\\
y_j\epsilon_i&=q_{ij}\epsilon_i y_j,&
\epsilon_jy_i&=q_{ij}y_i\epsilon_j&& (i<j),\\
\epsilon_j\epsilon_i&=-q_{ij}\epsilon_i\epsilon_j,&
\epsilon_i^2&=0,\qquad y_i\epsilon_i=\epsilon_i y_i.
\end{aligned}
$$
An integrating volume form is $\overline v=v\epsilon_1\cdots\epsilon_n$.

Give $y_i$ and $\epsilon_i$ auxiliary weight one and every element of $\Omega R$ weight zero. For $I=\{i_1<\cdots<i_t\}\subseteq\{1,\ldots,n\}$, put $\sigma_I=\sigma_{i_1}\cdots\sigma_{i_t}$ and $\epsilon_I=\epsilon_{i_1}\cdots\epsilon_{i_t}$. Then
$$
\overline\Omega^k\cong
\bigoplus_{I\subseteq\{1,\ldots,n\}}
(\Omega^{k-|I|}R)_{\sigma_I}\otimes_R Q,
$$
where a summand is zero unless $0\leq k-|I|\leq m$. Here $(P)_\tau$ denotes the right module with action $\alpha\cdot r=\alpha\tau(r)$, and the summand indexed by $I$ is placed in auxiliary weight $|I|$. In particular, all the modules of forms are finitely generated projective on the right.
\end{proposition}

\begin{proof}
Adjoin the variables successively. At step $j$, the automorphism of the previously constructed calculus acts by $s_j$ on $\Omega R$ and sends $y_i$ and $\epsilon_i$ to $q_{ij}y_i$ and $q_{ij}\epsilon_i$, respectively, for $i<j$. The commutativity of the $s_i$ and the fact that the $q_{ij}$ are nonzero scalars show directly that this assignment preserves all preceding relations and is invertible. It commutes with the differential. Applying the one-variable construction of \cite[Theorem 4.1]{BrzezinskiLomp2018} at each step gives the stated relations and integrability.

The quasi-commutative algebra $Q$ is an iterated Ore extension of endomorphism type by \cite[Theorem 2.3]{LezamaReyes2014}. The corresponding iterated Ore and square zero extensions therefore have the normal forms $\alpha\epsilon_I a$. The balancing rule is
$$
\alpha\epsilon_I r a=\alpha\sigma_I(r)\epsilon_I a,
$$
which explains the right twist in the displayed module decomposition. Indeed, if $P$ is a direct summand of $R^N$, then its twist $P_\tau$ is a direct summand of the corresponding twisted free module, and $P_\tau\otimes_R Q$ is a direct summand of $Q^N$. Thus twisting by an automorphism and the scalar extension occurring here preserve finite projectivity, so the finiteness hypotheses required at every step hold.

For connectedness, consider $\sum_{j\geq0}b_jy^j$ at a one-variable step. The component of its differential containing the new one-form is $\sum_{j\geq1}j b_jy^{j-1}\epsilon$. Its vanishing forces $b_j=0$ for $j>0$, by the normal form and the characteristic zero. The remaining equation is $d(b_0)=0$. Induction reduces this to connectedness of $\Omega R$. The top form is obtained by adjoining the new one-forms successively, giving $\overline v$.
\end{proof}

\subsection{Filtered duality and the lifting theorem}

All filtrations below are increasing, exhaustive and indexed by the integers, with zero components in sufficiently negative degrees (for more details on the subject, see \cite{VanOystaeyenHuishi1985}). For a nonnegatively filtered algebra $A$, a right module $P$ over $R=\mathcal{F}_0A$ and an integer $s$, the shifted induced module $(P\otimes_R A)\langle s\rangle$ has filtration $\mathcal{F}_t = P \otimes_R \mathcal{F}_{t-s}A$. All associated graded objects in this subsection refer to the auxiliary filtration, not to differential degree. The principle that an exhaustive bounded-below filtered map is invertible when its associated graded map is invertible is the standard filtered--graded technique \cite{Li2002,McConnellRobson2001}. Since the comparison with a filtered Hom requires additional projectivity and finiteness hypotheses, we state and prove the precise form needed here.

\begin{lemma}[Filtered duality]\label{filtered-dual}
Let $A$ be a nonnegatively filtered algebra with $\mathcal{F}_0A=R$ and associated graded ring $\mathcal{G}(A) = Q$ as above. Let $M$ be a bounded-below exhaustively filtered right $A$-module. Suppose there is a graded right $Q$-module isomorphism
$$
\mathcal{G}(M)\cong\bigoplus_{j=1}^t
(P_j\otimes_R Q)\langle s_j\rangle,
$$
where every $P_j$ is a finitely generated projective right $R$-module. Then $M$ is isomorphic, as a filtered right $A$-module, to $\bigoplus_j(P_j\otimes_R A)\langle s_j\rangle$ and is finitely generated projective on the right.

Equip $\operatorname{Hom}_A(M,A)$ with the filtration
$$
H_l = \left\{\phi\mid\phi(\mathcal{F}_tM)\subseteq \mathcal{F}_{t+l}A \ \text{for all} \ t\right\}.
$$
This filtration is exhaustive and bounded below, and taking principal symbols gives a natural isomorphism
$$
\mathcal{G}_H(\operatorname{Hom}_A(M,A)) 
\cong\underline{\operatorname{Hom}}_Q(\mathcal{G}(M),Q).
$$
The underlined $\underline{\operatorname{Hom}}$ is the direct sum of homogeneous maps of all auxiliary degrees; in this situation every right $Q$-linear map is a finite sum of homogeneous maps.
\end{lemma}

\begin{proof}
We first recall the standard filtered--graded isomorphism technique \cite{Li2002,McConnellRobson2001}. If a filtration-preserving map between exhaustive bounded-below filtered vector spaces has an invertible associated graded map, it is invertible and its inverse preserves the filtration. Injectivity follows by taking the highest nonzero symbol of an element of the kernel. To lift an element in the target, lift its leading symbol and subtract its image. The filtration degree strictly decreases. Repetition stops after finitely many steps because the filtration is bounded below. This also proves strictness.

For each $j$, lift the map $P_j\to\operatorname{gr}_{s_j}M$, $p\mapsto p\otimes1$, through $\mathcal{F}_{s_j}M\to\operatorname{gr}_{s_j}M$. Such a right $R$-linear lift exists by projectivity. Extending the lifts $A$-linearly gives a filtered map
$$
\bigoplus_j(P_j\otimes_R A)\langle s_j\rangle\longrightarrow M.
$$
Projectivity of $P_j$ also identifies the associated graded of each induced summand with $P_j\otimes_R Q$. The associated graded map is the prescribed isomorphism. The preceding argument proves that the filtered map is an isomorphism. An induced module $P_j\otimes_R A$ is a direct summand of a finite free right $A$-module, so $M$ is finitely generated projective.

Use this filtered decomposition to identify a right $A$-linear map $M\to A$ with a finite tuple of right $R$-linear maps $P_j\to A$. Under this identification,
$$
H_l\cong\bigoplus_j\operatorname{Hom}_R(P_j, \mathcal{F}_{s_j+l}A).
$$
Finite generation of each $P_j$ makes this filtration exhaustive; it is zero for sufficiently negative $l$. Applying $\operatorname{Hom}_R(P_j,-)$ to
$$
0\longrightarrow \mathcal{F}_{s_j+l-1}A\longrightarrow \mathcal{F}_{s_j+l}A
\longrightarrow Q_{s_j+l}\longrightarrow0
$$
is exact by projectivity. Consequently,
$$
H_l/H_{l-1}\cong\bigoplus_j\operatorname{Hom}_R(P_j,Q_{s_j+l}),
$$
which is precisely the degree-$l$ component of the graded Hom in the statement. Finite generation of the $P_j$ also bounds the finitely many degrees occurring in the image of any map into the graded direct sum $Q$. The constructed comparison is the principal-symbol map, and hence does not depend on the chosen lifts.
\end{proof}

The following proposition shows that skew PBW extensions are filtered rings and describes their associated graded rings.

\begin{proposition}[{\cite[Theorem 2.2]{LezamaReyes2014}}]\label{filtration}
If $A = \sigma(R)\langle x_1, \dotsc, x_n\rangle$ is a skew PBW extension over $R$, then $A$ is a filtered ring with the increasing filtration given by
\begin{equation}\label{eq1.3.1a}
\mathcal{F}_m(A):=\begin{cases} R, & {\rm if}\ \ m=0,\\ \left\{f\in A\mid {\rm deg}(f)\le m\right\}\cup \{0\}, & {\rm if}\ \ m\ge 1,
\end{cases}
\end{equation}
and the corresponding graded ring $\mathcal{G}(A)$ is a quasi-commutative skew PBW extension over $R.$ If $A$ is also bijective, then $\mathcal{G}(A)$ is a quasi-commutative bijective skew PBW extension over $R$. With the notation of Proposition \ref{graded-model}, $\mathcal{G}(A) = Q$.
\end{proposition}

The following is the first key result of the paper.

\begin{theorem}\label{filtered-lifting}
Assume the restrictions $\sigma_i$ admit the commuting differential extensions $s_i$ of Proposition \ref{graded-model}. Suppose there is a nonnegatively filtered differential graded algebra $(E,D)$ satisfying:
\begin{enumerate}
\item [\rm (1)] $E^0=A$ with its PBW filtration, and $\mathcal{F}_0E=\Omega R$ as differential graded algebras. 
\item [\rm (2)] The filtration is exhaustive and satisfies
$$
\mathcal{F}_s E^p \mathcal{F}_t E^q\subseteq \mathcal{F}_{s+t}E^{p+q} \quad {\rm and} \quad D(\mathcal{F}_sE^p)\subseteq \mathcal{F}_sE^{p+1}.
$$

\item [\rm (3)] There is an isomorphism of differential graded algebras, preserving auxiliary weights,
$$
\mathcal{G}_F(E,D)\cong(\overline\Omega,\overline d),
$$
which is the identity on $\Omega R$ and sends the symbols of $x_i$ and $Dx_i$ to $y_i$ and $\epsilon_i$.
\end{enumerate}
Then $(E,D)$ is a connected integrable $(m+n)$-dimensional differential calculus over $A$. Its modules of forms are finitely generated projective as right $A$-modules, and
$$
W=v\,Dx_1\cdots Dx_n
$$
is an integrating volume form. If $\operatorname{GKdim}(A)=m+n$, then $A$ is differentially smooth.
\end{theorem}

\begin{proof}
Put $N=m+n$. We verify the separate parts of the conclusion.

\emph{Density and dimension.} The graded model is generated by its degree-zero part and its differentials. An element of $E^k$ therefore has a principal symbol represented by a finite sum of products of lifted elements of $A$ and $D(A)$. Subtract this sum from the element and repeat at lower filtration degree. At weight zero this is the density condition in $\Omega R$. The process terminates, proving that $E$ is generated by $A$ and $D(A)$. The graded Leibniz rule then gives the usual density condition $E^k=A(D A)^k$. Since $\overline\Omega^k=0$ for $k>N$, boundedness below implies $E^k=0$ for $k>N$. The symbol of $W$ is $\overline v\neq0$, so $E^N\neq0$.

\emph{Connectedness.} Suppose $Da=0$ for $a\in A$. Its highest nonzero auxiliary symbol is annihilated by $\overline d$. Proposition \ref{graded-model} says that the kernel of $\overline d$ on $Q$ is $\Bbbk$. A nonzero symbol of positive weight cannot belong to this kernel. Thus $a\in \mathcal{F}_0 A=R$, and $d_Ra=0$ implies $a\in\Bbbk$.

\emph{Projectivity.} For every $k$, the associated graded module $\mathcal{G}(E)^k$ has exactly the induced decomposition in Proposition \ref{graded-model}. Apply Lemma \ref{filtered-dual} with the right modules $(\Omega^{k-|I|}R)_{\sigma_I}$ and shifts $|I|$. This proves finite generation and right projectivity of $E^k$.

\emph{Volume form.} Multiplication by $W$ defines right and left module maps from $A$ to $E^N$, with a filtration shift of $n$. Their associated graded maps are multiplication by $\overline v$, and are bijective because $\overline v$ is a two-sided free generator. The filtered argument in Lemma \ref{filtered-dual} makes both maps bijective. Hence $W$ is a volume form. Its coordinate map $\pi_W:E^N\to A$ is strict of auxiliary degree $-n$, with associated graded map $\pi_{\overline v}$. The relation $aW=W\nu_A(a)$ defines an algebra automorphism $\nu_A$.

\emph{Integrability.} For $0\leq k\leq N$, consider
$$
\ell_W^k:E^k\longrightarrow\operatorname{Hom}_A(E^{N-k},A),\qquad
\ell_W^k(\alpha)(\beta)=\pi_W(\alpha\beta).
$$
The dual on the right consists of right $A$-linear maps. Give it the Hom filtration $H$ of Lemma \ref{filtered-dual}. Since $\pi_W$ has auxiliary degree $-n$, the map $\ell_W^k$ is filtration-preserving if the target is reindexed as $G_s=H_{s-n}$. The dual comparison of that lemma identifies its associated graded map with
$$
\ell_{\overline v}^k:\overline\Omega^k\longrightarrow
\operatorname{Hom}_Q(\overline\Omega^{N-k},Q).
$$
This map is bijective by Proposition \ref{graded-model}. Both the source and the reindexed target have exhaustive bounded-below filtrations. Thus every $\ell_W^k$ is bijective. The volume-form criterion in \cite[Theorem 2.2]{BrzezinskiSitarz2017} proves integrability. Together with connectedness, dimension and the stated growth equality, the definition of differential smoothness \cite[Definition 2.4]{BrzezinskiSitarz2017} proves the last assertion.
\end{proof}

\begin{remark}\label{differential-pbw-hypothesis}
The third hypothesis of Theorem \ref{filtered-lifting} is a differential PBW condition, not a consequence of the PBW basis of $A$ alone. In an application one must construct $E$, check that $D$ preserves every defining relation, and establish the claimed normal forms in every differential degree. Neither associativity of $A$ nor commutativity of coefficient automorphisms replaces these checks. The theorem does not assert that every PBW deformation of a differentially smooth algebra is differentially smooth. The examples below verify the differential PBW condition by explicit associative constructions.
\end{remark}

\subsection{Growth}

The Gelfand--Kirillov dimension of PBW extensions was studied by Matczuk \cite{Matczuk1988}, and corresponding estimates for SPBW extensions were developed by the second author \cite{Reyes2013}. The following weighted version is tailored to the hypotheses of the lifting theorem and is proved here because it does not require the linear condition $\delta_i(V)\subseteq V$.

\begin{lemma}\label{growth}
Let $R$ be affine of finite Gelfand--Kirillov dimension and let $A$ have the SPBW presentation preceding Theorem \ref{filtered-lifting} with $q_{ij}\in\Bbbk^\times$. Suppose that $R$ has a finite-dimensional generating subspace $V$ containing $1$, with $\sigma_i(V)\subseteq V$ for every $i$. Then
$$
\operatorname{GKdim}(A)=\operatorname{GKdim}(R)+n.
$$
No linear bound $\delta_i(V)\subseteq V$ is required.
\end{lemma}

\begin{proof}
Since there are finitely many maps and coefficients, choose an integer $w\geq1$ such that
$$
\delta_i(V)\subseteq V^{w+1},\qquad
r_k^{(i,j)}\in V^w\ (k\geq1),\qquad r_0^{(i,j)}\in V^{2w}.
$$
Give elements of $V$ weight one and each $x_i$ weight $w$. The spaces
$$
G_lA=\sum_{s+w|\alpha|\leq l}V^s x^\alpha
$$
form a multiplicative filtration. Indeed, the relations moving $x_i$ across $V$ do not increase weight; the twisted Leibniz rule gives $\delta_i(V^s)\subseteq V^{s+w}$. The relations ordering the $x_i$ also do not increase weight, by the bounds above and the scalar leading coefficients. Successive PBW reductions establish multiplicativity.

Let $U=V+\Bbbk x_1+\cdots+\Bbbk x_n$. Then $U^l\subseteq G_{wl}A$, so
$$
\dim_\Bbbk U^l\leq\binom{l+n}{n}\dim_\Bbbk V^{wl}.
$$
On the other hand, the PBW basis makes the sum $\sum_{|\alpha|\leq l}V^l x^\alpha$ direct, and this sum lies in $U^{2l}$. Hence
$$
\dim_\Bbbk U^{2l}\geq\binom{l+n}{n}\dim_\Bbbk V^l.
$$
Taking logarithmic upper limits, as in the standard definition and comparison arguments for Gelfand--Kirillov dimension \cite{KrauseLenagan2000}, proves both inequalities and the assertion.
\end{proof}

\begin{corollary}\label{spbw-smoothness}
Suppose $R$ is differentially smooth with respect to the calculus fixed at the beginning of this section and $m=\operatorname{GKdim}(R)$. Under the hypotheses of Theorem \ref{filtered-lifting}, if a generating subspace $V$ satisfies the assumptions of Lemma \ref{growth}, then $A$ is differentially smooth of dimension $m+n$.
\end{corollary}

\begin{proof}
Apply Lemma \ref{growth} and Theorem \ref{filtered-lifting}.
\end{proof}

\subsection{A mixed Ore lifting theorem}

For $\delta=0$, the following construction reduces to the one-variable skew polynomial lifting proved in \cite[Theorem 4.1]{BrzezinskiLomp2018}. The theorem below treats a nonzero $\sigma$-derivation under the stronger requirement that both $\sigma$ and $\delta$ extend compatibly to the whole coefficient calculus.

\begin{theorem}\label{mixed-ore}
Let $(\Omega R,d_R)$ satisfy the standing assumptions. Suppose $\sigma$ is a degree-preserving automorphism of $\Omega R$ and $\delta$ is a degree-zero $\sigma$-derivation of $\Omega R$, satisfying
$$
\sigma d_R=d_R\sigma,\qquad \delta d_R=d_R\delta, \quad {\rm and} \quad \sigma\delta=\delta\sigma.
$$
Thus $\delta(\alpha\beta)=\sigma(\alpha)\delta(\beta)+\delta(\alpha)\beta$, without a graded sign. Use the same symbols for the restrictions to $R$, and set $A=R[x;\sigma,\delta]$.

Then $A$ admits a connected integrable $(m+1)$-dimensional calculus extending $\Omega R$. It is generated by $\Omega R$, $x$, and $\eta=Dx$, with
$$
\begin{aligned}
x\alpha&=\sigma(\alpha)x+\delta(\alpha),\\
\eta\alpha&=(-1)^p\sigma(\alpha)\eta\quad(\alpha\in\Omega^pR),\\
\eta x&=x\eta,\qquad \eta^2=0,\qquad D\eta=0.
\end{aligned}
$$
Its integrating volume form is $W=v\eta$. If $\sigma(v)=vu$ and $\delta(v)=vh$, then $u\in R^\times$, $h\in R$, and
$$
\nu_A(r)=\sigma^{-1}(\nu_R(r)) \quad {\rm and} \quad \nu_A(x)=\sigma^{-1}(u)x+\sigma^{-1}(h).
$$
If $m=\operatorname{GKdim}(R)$ and $\operatorname{GKdim}(A)=m+1$, the algebra $A$ is differentially smooth. In particular, the growth equality follows from Lemma \ref{growth} when $\sigma(V)\subseteq V$ for a finite generating subspace $V$ containing $1$.
\end{theorem}

\begin{proof}
Consider the Ore extension $S = (\Omega R)[x;\sigma,\delta]$, where $x$ has differential degree zero. The map
$$
T(\alpha)=(-1)^p\sigma(\alpha)\quad {\rm for } \ \alpha\in\Omega^pR, \quad {\rm and} \quad T(x)=x
$$
is an automorphism of $S$. Indeed, $T$ preserves the Ore relation due to $\sigma\delta=\delta\sigma$. The inverse is induced by the parity automorphism composed with $\sigma^{-1}$. Define
$$
E=S[\eta;T]/\langle \eta^2\rangle.
$$
Since $T$ is an automorphism, this is an associative algebra with the direct normal form $S\oplus S\eta$. Give $\eta$ differential degree one.

Define $D|_{\Omega R}=d_R$, $D(x)=\eta$, and $D(\eta)=0$ on the free graded algebra and extend by the graded Leibniz rule. It descends to $E$. For example, for $\alpha\in\Omega^pR$, differentiating the Ore relation gives
$$
\eta\alpha+x d_R\alpha-\sigma(d_R\alpha)x
-(-1)^p\sigma(\alpha)\eta-\delta(d_R\alpha)=0,
$$
by the defining relations of $E$. Differentiating $\eta\alpha=(-1)^p\sigma(\alpha)\eta$ gives zero by the same relation for $d_R\alpha$. Differentiating $\eta x=x\eta$ gives $-2\eta^2=0$, and $D(\eta^2)=0$. Relations inside $\Omega R$ are already preserved. The square $D^2$ is a degree-two derivation and vanishes on the generators, so $D^2=0$.

Filter $E$ by assigning weight one to $x$ and $\eta$, and weight zero to $\Omega R$. The displayed associative normal form shows that its associated graded is exactly the model of Proposition \ref{graded-model} for $n=1$. Theorem \ref{filtered-lifting} gives connectedness, finite right projectivity, integrability and the volume form.

Since $\sigma$ takes a free generator of $\Omega^mR$ to another free generator, $u$ is a unit. Finally,
$$
r v\eta = v\eta\,\sigma^{-1}(\nu_R(r)) \quad {\rm and} \quad xv\eta = v(ux+h)\eta = v\eta\bigl(\sigma^{-1}(u)x+\sigma^{-1}(h)\bigr),
$$
which proves the formulas for the volume automorphism. Its invertibility also follows from the two-sided volume form property already established.
\end{proof}

\begin{example}\label{polynomial-ore}
Let $R=\Bbbk[t]$ with its ordinary one-dimensional calculus, let $p\in\Bbbk[t]$, and take $\sigma=\operatorname{id}_R$. The derivation $\delta(t)=p(t)$ extends to $\Omega R$ by setting $\delta(dt)=p'(t)dt$ and commutes with $d_R$. Theorem \ref{mixed-ore} yields a connected integrable two-dimensional calculus on the algebra 
$$
A=\Bbbk\langle t,x\rangle/(xt-tx-p(t)),
$$
with $x\,dt=dt\,x+p'(t)dt$, $dx\,t=t\,dx$, $x\,dx=dx\,x$, and $dx\wedge dt=-dt\wedge dx$. The volume form $dt\wedge dx$ satisfies $\nu_A(t)=t$ and $\nu_A(x)=x+p'(t)$. Differential smoothness for this family of algebras was previously obtained in \cite[Proposition 3.3]{Brzezinski2015}.
\end{example}

\subsection{Explicit conditions on SPBW extensions}\label{explicit-data}

Theorem \ref{filtered-lifting} separates the differential PBW condition from integrability. The next result gives a class for which the differential PBW condition follows from identities on the coefficient calculus, rather than from an additional existence assumption. It complements the extension procedures for endomorphisms and derivations considered in \cite[Section 2.1]{RubianoReyes2024DSSPBWNote}. Here the maps act on the whole calculus, and the coefficient forms are retained.

\begin{theorem}\label{explicit-multivariable}
Let $(\Omega R,d_R)$ satisfy the standing assumptions. For $1\leq i\leq n$, let $s_i$ be a degree-preserving automorphism of $\Omega R$ and let $t_i$ be a degree-zero $s_i$-derivation. Suppose that
\begin{equation}\label{individual-data}
s_i d_R = d_Rs_i,\qquad t_i d_R = d_Rt_i, \quad {\rm and} \quad s_it_i = t_is_i,
\end{equation}
and, for nonzero scalars $q_{ij}$ and every $i<j$, that 
\begin{equation}\label{cross-data}
\begin{aligned}
s_js_i = &\ s_is_j, & s_jt_i = &\ q_{ij}t_is_j,\\
t_js_i = &\ q_{ij}s_it_j, & t_jt_i = &\ q_{ij}t_it_j.
\end{aligned}
\end{equation}
All these identities are identities of maps on $\Omega R$. Write $\sigma_i=s_i|_R$ and $\delta_i=t_i|_R$. Then the algebra generated by $R$ and $x_1,\ldots,x_n$, subject to
\begin{equation}\label{explicit-presentation}
x_ir=\sigma_i(r)x_i+\delta_i(r),\qquad
x_jx_i=q_{ij}x_ix_j \quad {\rm for\ all} \ i < j,
\end{equation}
is a bijective SPBW extension. It admits a connected integrable $(m+n)$-dimensional calculus with finitely generated projective right modules of forms and integrating volume form $W=v\,Dx_1\cdots Dx_n$. If $R$ is differentially smooth with respect to $\Omega R$ and $\sigma_i(V)\subseteq V$ for a finite-dimensional generating subspace $V$ containing $1$, then this extension is differentially smooth of dimension $m+n$.
\end{theorem}

\begin{proof}
By induction, we construct the algebra and its calculus simultaneously. For $n=1$, this is the content of Theorem \ref{mixed-ore}. Suppose that the construction has been made for the first $j-1$ variables, and denote its calculus by $E_{j-1}$. Put $\eta_i=Dx_i$. Define maps on its generators by
\[
\begin{aligned}
\widehat s_j|_{\Omega R} = &\, s_j, &
\widehat s_j(x_i) = &\, q_{ij}x_i, &
\widehat s_j(\eta_i) = &\, q_{ij}\eta_i,\\
\widehat t_j|_{\Omega R} = &\, t_j, &
\widehat t_j(x_i) = &\, 0,&
\widehat t_j(\eta_i) = &\, 0 \quad {\rm for}\ i < j.
\end{aligned}
\]
We verify that $\widehat s_j$ is an automorphism and that $\widehat t_j$ extends to a $\widehat s_j$-derivation of $E_{j-1}$. The previously constructed mixed relations are
\[
x_i\alpha=s_i(\alpha)x_i+t_i(\alpha),\qquad
\eta_i\alpha=(-1)^p s_i(\alpha)\eta_i
\quad(\alpha\in\Omega^pR).
\]
Applying $\widehat s_j$ to the first relation reduces its compatibility to $s_js_i=s_is_j$ and $s_jt_i=q_{ij}t_is_j$. The second relation is preserved by $s_js_i=s_is_j$. The remaining relations only involve the $x_i$, the $\eta_i$ and scalar coefficients, and are preserved by the displayed rescalings. Replacing $s_j$ and the scalars $q_{ij}$ by their inverses gives the inverse map.

For the derivation, applying the $\widehat s_j$-Leibniz rule to the first mixed relation gives
$$
q_{ij}x_it_j(\alpha)-t_js_i(\alpha)x_i-t_jt_i(\alpha).
$$
After moving $x_i$ past $t_j(\alpha)$, this becomes
$$
\bigl(q_{ij}s_it_j(\alpha)-t_js_i(\alpha)\bigr)x_i
+q_{ij}t_it_j(\alpha)-t_jt_i(\alpha) = 0.
$$
For the second mixed relation the corresponding expression is given by 
$$
(-1)^p\bigl(q_{ij}s_it_j(\alpha)-t_js_i(\alpha)\bigr)\eta_i = 0.
$$
All relations involving only earlier $x_i$ and $\eta_i$ are annihilated, because $\widehat t_j$ is zero on those generators and on scalars. Its compatibility with the relations inside $\Omega R$ follows from the hypothesis that $t_j$ is already a derivation of that calculus. Thus the two maps are well defined. They commute with $D$, and $\widehat s_j\widehat t_j=\widehat t_j\widehat s_j$; these identities hold on $\Omega R$ by \eqref{individual-data}, and on $x_i,\eta_i$ by construction, hence on all products by their respective Leibniz rules.

We may therefore apply Theorem \ref{mixed-ore} to $E_{j-1}$ and adjoin $x_j$ and $\eta_j=Dx_j$. In particular, the additional relations are
$$
\begin{aligned}
x_j\alpha = &\,  s_j(\alpha)x_j+t_j(\alpha),&
\eta_j\alpha = &\, (-1)^p s_j(\alpha)\eta_j,\\
x_jx_i = &\, q_{ij}x_ix_j,&
x_j\eta_i = &\, q_{ij}\eta_i x_j,\\
\eta_jx_i = &\, q_{ij}x_i\eta_j,&
\eta_j\eta_i = &\, -q_{ij}\eta_i\eta_j,\\
x_j\eta_j = &\,  \eta_jx_j,&\eta_j^2 = &\, 0.
\end{aligned}
$$
The Ore and square-zero constructions give the normal forms at each step; in particular, they prove the SPBW basis of the algebra in \eqref{explicit-presentation}, rather than assume it. The calculus remains connected and integrable, and its modules of forms remain finitely generated projective on the right. Induction proves the first assertion and the stated volume form. The last assertion follows from Lemma \ref{growth}.
\end{proof}

\begin{example}\label{mixed-quantum}
Let $R=\Bbbk[t]$ with its usual calculus, and fix $q\in\Bbbk^\times$. Take
\[
s_1 = \operatorname{id}_R, \quad t_1 = \frac{\partial}{\partial t}, \quad
s_2(t) = q^{-1}t, \quad s_2(dt)=q^{-1}dt, \quad {\rm and} \ t_2 = 0,
\]
where $t_1(dt)=0$, and put $q_{12}=q$. The nontrivial compatibility is $s_2t_1=qt_1s_2$, which follows on polynomial coefficients and on their differentials. Thus Theorem \ref{explicit-multivariable} applies to
$$
A = \Bbbk\{ t,x,y\} / 
\langle xt - tx - 1,\ yt - q^{-1}ty,\ yx - qxy\rangle.
$$
This is a {\em three-dimensional skew polynomial algebra} with a nonzero coefficient derivation, and belongs to the families investigated by the authors in \cite{ReyesSarmiento2022,RubianoReyes2024DSBiquadraticAlgebras}. The present construction realizes this case as a transfer from $\Bbbk[t]$. Its integrating volume form is $W=dt\wedge dx\wedge dy$, and direct use of the mixed relations gives
$$
\nu_A(t) = qt, \quad \nu_A(x) = q^{-1}x, \quad {\rm and} \quad \nu_A(y)=y.
$$
For instance, $x$ commutes with $dt$ and $dx$, while $x\,dy=q^{-1}dy\,x$; similarly the factors $q^{-1}$ and $q$ arising when $y$ is moved past $dt$ and $dx$ cancel. Since $V=\Bbbk+\Bbbk t$ is invariant under both coefficient automorphisms, we get $\operatorname{GKdim}(A)=3$.
\end{example}

\subsection{Non-diagonal PBW lifting from Lie actions}

The next construction allows the commutator of two adjoined generators to contain a third generator. In \cite[Section 4.1 and Proposition 4.4]{MajidTao2016}, Majid and Tao associated connected bicovariant differential exterior algebras of classical dimension on enveloping algebras with compatible pre-Lie structures, obtaining the relation $[x, dy] = d(x\circ y)$. We use their calculus as the graded Lie-theoretic starting point, extend it over a differential coefficient algebra, allow a scalar cocycle, and prove integrability by filtered lifting.

\begin{definition}[{\cite[Section 4.1]{MajidTao2016}}]\label{prelie-lifting}
A {\em compatible pre-Lie} product on a finite-dimensional Lie algebra $\mathfrak g$ is a bilinear product $x\circ y$ such that
$$
x \circ y - y\circ x = [x, y]_{\mathfrak g},\qquad [L_x, L_y] = L_{[x,y]_{\mathfrak g}}, \quad {\rm and} \quad L_x(y) = x\circ y.
$$
A {\em differential action} of $\mathfrak g$ on $\Omega R$ is a Lie algebra homomorphism $\rho:\mathfrak g\to\operatorname{Der}_0(\Omega R)$ with $\rho_x d_R = d_R\rho_x$ for every $x$.
\end{definition}

\begin{theorem}\label{Tprelie-lifting}
Let $\mathfrak g$ be an $n$-dimensional Lie algebra with a compatible pre-Lie product and a differential action $\rho$ on $\Omega R$. Let $c:\mathfrak g\times\mathfrak g\to\Bbbk$ be an alternating bilinear map satisfying the Chevalley--Eilenberg $2$-cocycle condition for trivial coefficients \cite{ChevalleyEilenberg1948}, namely,
$$
c([x, y]_{\mathfrak g}, z)+c([y, z]_{\mathfrak g}, x) + c([z, x]_{\mathfrak g}, y) = 0 
$$
{\rm (}the case $c=0$ is allowed{\rm )}. Let $A$ be generated by $R$ and a linear copy of $\mathfrak g$, with relations given by
$$
xr - rx = \rho_x(r) \quad {\rm and} \quad xy - yx = [x, y]_{\mathfrak g} + c(x, y).
$$
Then $A$ is an SPBW extension of derivation type. It admits a connected integrable $(m+n)$-dimensional calculus whose modules are finitely generated projective on the right. If $R$ is differentially smooth with $m=\operatorname{GKdim}(R)$, then
$$
\operatorname{GKdim}(A)=m+n
$$
and $A$ is differentially smooth.

More precisely, write $\eta_x = Dx$, linearly in $x\in\mathfrak g$. The mixed and exterior relations are
$$
\begin{aligned}
x\alpha - \alpha x = &\ \rho_x(\alpha), & \eta_x\alpha = &\ (-1)^p\alpha\eta_x \quad {\rm for}\ \alpha\in\Omega^p R,\\
x \eta_y - \eta_y x = &\ \eta_{x\circ y}, & \eta_x \eta_y  = &\  - \eta_y \eta_x, \qquad \eta_x^2=0.
\end{aligned}
$$
The differential is $D|_{\Omega R}= d_R$, $Dx = \eta_x$, and $D\eta_x = 0$. For an ordered basis $x_1, \dotsc, x_n$ of $\mathfrak g$, put
$$
W = v\eta_{x_1} \dotsc \eta_{x_n} \quad {\rm and} \quad \rho_x(v) = v h_x.
$$
Then $W$ is an integrating volume form with 
$$
\nu_A(r) = \nu_R(r) \quad {\rm and} \quad \nu_A(x) = x + h_x + \operatorname{tr}(L_x).
$$
\end{theorem}

\begin{proof}
Set $B = \Omega R\, \widehat\otimes \, \Lambda(\mathfrak g)$, with the graded tensor product multiplication; the copy of $x\in\mathfrak g$ in the exterior factor is denoted $\eta_x$ and has differential degree one. For each $x$, define a degree-zero derivation $\mathcal L_x$ of $B$ by its action $\rho_x$ on $\Omega R$ and $L_x$ on the exterior generators. The equality $[L_x, L_y] = L_{[x, y]}$, together with the corresponding equality for $\rho$, shows
$$
[\mathcal L_x, \mathcal L_y] = \mathcal L_{[x,y]_{\mathfrak g}}.
$$
The extension of an endomorphism of $\mathfrak g$ to an exterior derivation preserves the exterior relations. The tensor product sign rule preserves the cross relations. Thus these derivations are well defined.

For completeness, the scalar term can be handled by the standard central extension associated with a Lie-algebra $2$-cocycle \cite{ChevalleyEilenberg1948}. Let $\widehat{\mathfrak g}=\mathfrak g\oplus\Bbbk T$ with $T$ central and bracket
$$
[x, y]_{\widehat{\mathfrak g}} = [x, y]_{\mathfrak g} + c(x, y)T.
$$
The displayed cocycle identity is exactly the Jacobi condition. Let $T$ act trivially on $B$, and form the standard smash product $B\#U(\widehat{\mathfrak g})$, where $xb - bx = \mathcal L_x(b)$ (for smash products and enveloping algebra actions, see \cite{Montgomery1993}), and quotient by the central relation $T=1$. The Poincar{\'e}--Birkhoff--Witt theorem then gives, with $T$ ordered last, the resulting associative graded algebra $E$ the vector-space normal form \cite{McConnellRobson2001}, i.e., 
$$
E\cong\Omega R\otimes_\Bbbk\Lambda(\mathfrak g)
\otimes_\Bbbk\operatorname{span}_{\Bbbk}\{x_1^{a_1}\cdots x_n^{a_n}\mid a_i\in\mathbb N\}.
$$
Its differential degree-zero part is precisely the presented algebra $A$, proving its SPBW basis over $R$. This argument works unchanged when $c=0$.

Now, extend the stated assignments by the graded Leibniz rule. Differentiating the relation $x\alpha - \alpha x = \rho_x(\alpha)$ yields
$$
\eta_x \alpha - (-1)^p\alpha\eta_x + 
x d_R\alpha - (d_R\alpha)x - \rho_x (d_R\alpha) = 0.
$$
Differentiating the relation between two even generators yields
$$
\eta_{x \circ y} - \eta_{y\circ x} - \eta_{[x, y]_{\mathfrak g}}=0,
$$
using the first pre-Lie identity and $D(c(x, y)) = 0$. Differentiating $x\eta_y - \eta_y x = \eta_{x \circ y}$ gives $\eta_x \eta_y + \eta_y \eta_x = 0$. The tensor product and exterior relations are also preserved. The assignments vanish twice on every generator, so $D^2=0$.

Assign auxiliary weight one to each $x_i$ and $\eta_{x_i}$ and weight zero to $\Omega R$. Each term involving $\rho$, $\circ$, a Lie bracket or $c$ has smaller auxiliary weight than its leading commutation term. The PBW normal form just established identifies the associated graded DGA with Proposition \ref{graded-model} for $s_i=\operatorname{id}$ and $q_{ij}=1$. Theorem \ref{filtered-lifting} applies. Lemma \ref{growth} gives growth additivity: every finite generating subspace of $R$ containing $1$ is invariant under the identity coefficient automorphisms.

The exterior derivation induced by $L_x$ acts on $\Lambda^n(\mathfrak g)$ by $\operatorname{tr}(L_x)$: expanding its action on the ordered top wedge, only the diagonal matrix entries survive, since all other terms repeat a basis vector. Writing $\eta_{\mathrm{top}}=\eta_{x_1}\cdots\eta_{x_n}$, we obtain
$$
x(v\eta_{\mathrm{top}})
= v\eta_{\mathrm{top}}x + v h_x\eta_{\mathrm{top}}
+v\operatorname{tr}(L_x)\eta_{\mathrm{top}}.
$$
The exterior generators commute with $R$, so this is $W(x + h_x+\operatorname{tr}(L_x))$. The formula for $r\in R$ follows from $rv=v\nu_R(r)$. The two-sided volume property gives an automorphism, not merely an endomorphism.
\end{proof}

\begin{corollary}\label{matrix-criterion}
Let $c_{ij}^k,\lambda_{ij}\in\Bbbk$ be skew-symmetric in $i,j$, and let $\partial_i$ be degree-zero derivations of $\Omega R$ commuting with $d_R$. Suppose there exist matrices $B_1,\ldots,B_n\in M_n(\Bbbk)$ such that, writing $b_{ij}^k=(B_i)_{kj}$,
\begin{equation}\label{matrix-prelie}
b_{ij}^k-b_{ji}^k=c_{ij}^k, \quad {\rm and} \quad [B_i,B_j]=\sum_k c_{ij}^kB_k,
\end{equation}
and
\begin{equation}\label{matrix-action}
[\partial_i,\partial_j]=\sum_k c_{ij}^k\partial_k, \quad {\rm and} \quad \sum_l\bigl(c_{ij}^l\lambda_{lk}+c_{jk}^l\lambda_{li}
+c_{ki}^l\lambda_{lj}\bigr)=0.
\end{equation}
Then the algebra presented by
$$
x_ir-rx_i=\partial_i(r),\qquad
x_ix_j-x_jx_i=\sum_k c_{ij}^kx_k+\lambda_{ij}
$$
is an SPBW extension admitting the calculus of Theorem \ref{Tprelie-lifting}, with
$$
x_i\,dx_j-dx_j\,x_i=\sum_k b_{ij}^kdx_k.
$$
In particular, it is differentially smooth when $R$ is differentially smooth with respect to the standing calculus. If $\partial_i(v)=v h_i$, the volume automorphism satisfies
$$
\nu_A(r)=\nu_R(r) \quad {\rm and} \quad \nu_A(x_i)=x_i+h_i+\operatorname{tr}(B_i).
$$
\end{corollary}

\begin{proof}
On the vector space with basis $x_1, \dotsc, x_n$, define $x_i\circ x_j = \sum_kb_{ij}^kx_k$. Conditions \eqref{matrix-prelie} are exactly the identities for a pre-Lie product whose commutator has structure constants $c_{ij}^k$. In particular, that commutator is a Lie bracket \cite[Section 4.1]{MajidTao2016}. The first identity in \eqref{matrix-action} defines the differential action $\rho_{x_i} = \partial_i$, and the second is the scalar cocycle condition for $c(x_i, x_j) = \lambda_{ij}$. Theorem \ref{Tprelie-lifting} gives all the assertions, including the PBW basis and the growth equality. Thus the finite matrix identities replace the search for an unspecified differential PBW deformation in this class.
\end{proof}

\begin{corollary}\label{associative-prelie}
Let $B$ be a finite-dimensional associative $\Bbbk$-algebra, and let $B^{-}$ be its commutator Lie algebra. Then $U(B^{-})$ is differentially smooth of dimension $\dim_\Bbbk B$. More generally, the same lifting applies over $R$ whenever $B^{-}$ acts differentially on $\Omega R$. In particular, taking $B=M_l(\Bbbk)$ gives a connected integrable $l^2$-dimensional calculus on $U(\mathfrak{gl}_l)$.
\end{corollary}

\begin{proof}
Every associative algebra is pre-Lie under its multiplication \cite[Section 4.1]{MajidTao2016}; explicitly, $x\circ y = xy$ satisfies both identities since $[L_x, L_y] =L_{xy - yx}$. Apply Theorem \ref{Tprelie-lifting} with $c = 0$. For the first and last statements take $R = \Bbbk$ with its zero-dimensional calculus. The normal-form and integrability conclusions are those already proved, not an inference from homological smoothness.
\end{proof}

\begin{example}\label{heisenberg-lifting}
Let
$$
H = \Bbbk\{x, y, z\} / 
\langle xy - yx - z,\ xz - zx,\ yz - zy\rangle.
$$
On the Heisenberg Lie algebra, set $x\circ y = z$ and all other products of basis elements equal to zero. Then $[x, y]_{\mathfrak g}= z$, and $L_x(y) = z$ is the only nonzero value among the $L$'s. In particular, $[L_x, L_y] = 0 = L_z$ and all the pre-Lie identities hold. Apply Theorem \ref{Tprelie-lifting} with $R=\Bbbk$ and $c=0$.

Writing $a = dx$, $b = dy$, $e = dz$, the resulting first-order calculus is free on the right with basis $a, b, e$. The only nonzero commutator between an algebra generator and a basic one-form is $xb - b x = e$. The basic one-forms anticommute and have square zero. Consequently,
$$
\Omega^2H=beH\oplus aeH\oplus abH,\qquad
\Omega^3H=abeH,\qquad\Omega^kH=0\quad {\rm for}\ k > 3.
$$
The volume form $W = abe$ is central. In particular, differentiating the relation $xy - yx = z$ gives $ay + xb - bx - ya = e$, which holds without expressing $e$ as a right linear combination of $a$ and $b$.

We give an independent verification of the perfect pairings. Let $\partial_x$ be the derivation of $H$ determined by $\partial_x(x) = 1$ and $\partial_x(y) = \partial_x(z)=0$. For every $f\in H$,
$$
fb = bf + e\partial_x(f),\qquad fa=af,\qquad fe=ef.
$$
For $\alpha=af+bg+eh$ and $\beta=beu-aev+abw$, direct multiplication gives
$$
\begin{aligned}
\bigl(\ell_W^1(\alpha)(be),\ell_W^1(\alpha)(-ae),
\ell_W^1(\alpha)(ab)\bigr)&=(f,g,h-\partial_x(g)),\\
\bigl(\ell_W^2(\beta)(a),\ell_W^2(\beta)(b),
\ell_W^2(\beta)(e)\bigr)&=(u,v+\partial_x(w),w).
\end{aligned}
$$
Note that both maps are bijective: the inverses recover $h$ by adding $\partial_x(g)$, and recover $v$ by subtracting $\partial_x(w)$. The degree-zero and degree-three pairings are bijective because $W$ is a central two-sided free generator. This proves integrability directly.

For connectedness, differentiating a PBW monomial gives, with terms of zero coefficient omitted,
$$
\begin{aligned}
d(x^r y^s z^t) = {}& r ax^{r-1}y^sz^t + s bx^ry^{s-1}z^t\\
& + e\bigl(rsx^{r-1} y^{s-1} z^t + tx^r y^s z^{t-1}\bigr).
\end{aligned}
$$
If $df = 0$, its $a$-component first removes all positive powers of $x$; its $b$-component then removes all positive powers of $y$; the $e$-component removes positive powers of $z$. Thus $f\in\Bbbk$. Since $H$ is the enveloping algebra of the three-dimensional Heisenberg Lie algebra, the PBW theorem and the standard growth computation for enveloping algebras give $\operatorname{GKdim}(H)=3$ \cite{KrauseLenagan2000,McConnellRobson2001}. Hence $H$ is differentially smooth.

This example also explains why bimodule generation cannot be used as a rank argument: $e = xb - bx$ belongs to the bimodule generated by $b$, but the right module of one-forms still has rank three and its top form is nonzero. Moreover, $H$ is generated as an algebra by $x, y$ alone, while the constructed connected integrable calculus has dimension three.

In the notation of \cite[equation (2.9)]{RubianoReyes2024DSBiquadraticAlgebras}, take $x_1 = x$, $x_2 = y$, $x_3 = z$, $q_1 = q_2 = q_3 = 1$ and $c = -1$, with all other lower coefficients zero. The example therefore gives a counterexample to the unrestricted non-smoothness assertion in \cite[Theorem 3.3]{RubianoReyes2024DSBiquadraticAlgebras}. The implication from bimodule generation by two forms to vanishing of degree three does not apply: here $e = xb - bx$, yet $abe\neq0$. This observation concerns that negative assertion, not the positive constructions used for comparison above.
\end{example}

\begin{example}\label{nontrivial-base}
Take $R=\Bbbk[u,v]$ with its ordinary two-dimensional calculus. Let the Heisenberg algebra act on $R$ by
$$
\rho_x = \frac{\partial}{\partial u}, \quad
\rho_y = u\frac{\partial}{\partial v},\quad {\rm and} \quad \rho_z = \frac{\partial}{\partial v},
$$
and extend these derivations to forms by $\rho_T(dr)=d(\rho_T(r))$. They commute with $d_R$ and satisfy $[\rho_x, \rho_y] = \rho_z$, with the other brackets zero. Use the product of Example \ref{heisenberg-lifting}. The resulting SPBW extension has, in addition to $[x, y] = z$ and centrality of $z$ within $\mathfrak g$, the relations
$$
[x,u] = 1,\quad[x,v]=0,\quad[y, u]=0,\quad[y,v] = u,
\quad[z,u]=0,\quad[z,v]=1.
$$
Here $[y,dv] = du$ and $[x, dy] = dz$ are non-diagonal form relations. Theorem \ref{Tprelie-lifting} gives a connected integrable five-dimensional calculus and $\operatorname{GKdim}(A)=5$. Since all three vector fields have zero divergence with respect to $du\wedge dv$, and all $L_T$ have trace zero, its integrating volume form $du\wedge dv\wedge dx \wedge dy \wedge dz$ is central.
\end{example}

\subsection{Consequences and relation with previous results}\label{applications}

The preceding theorems apply to coefficient algebras that need not be commutative. We now record explicit consequences over polynomial algebras and relate them to the families studied by the authors in \cite{RubianoReyes2024DSSPBWKt,RubianoReyes2024DSSPBWNote,RubianoReyes2024DSBiquadraticAlgebras,RubianoReyes2025DIF,RubianoReyes2025BAG}. The purpose is to recover specified families by a common construction, not to claim that every parameter range in those papers follows from the same set of hypotheses.

\begin{corollary}\label{affine-polynomial-base}
Let $R=\Bbbk[t_1,\ldots,t_m]$, and let $\sigma_1,\ldots,\sigma_n$ be commuting affine automorphisms of $R$. Write $t=(t_1,\ldots,t_m)^{\mathsf T}$ and
$$
\sigma_i(t)=M_it+b_i,\qquad M_i\in\operatorname{GL}_m(\Bbbk), \quad {\rm for} \ b_i\in\Bbbk^m.
$$
Equivalently, $M_iM_j = M_jM_i$ and $M_ib_j+b_i=M_jb_i+b_j$. For arbitrary $q_{ij}\in\Bbbk^\times$, the SPBW extension with relations given by 
$$
x_ir=\sigma_i(r)x_i,\qquad x_jx_i=q_{ij}x_ix_j\quad(i<j)
$$
is differentially smooth of dimension $m+n$. It has integrating volume form
$$
W=dt_1\wedge\cdots\wedge dt_m\wedge dx_1\wedge\cdots\wedge dx_n,
$$
and, with $S = \sigma_1 \circ \cdots \circ \sigma_n$, its volume automorphism is
\begin{equation}\label{affine-volume}
\begin{aligned}
\nu_A(r)&=S^{-1}(r), \quad {\rm and} \\
\nu_A(x_i)&=\det(M_i)
\left(\prod_{j<i}q_{ji}\right)
\left(\prod_{j>i}q_{ij}^{-1}\right)x_i.
\end{aligned}
\end{equation}
\end{corollary}

\begin{proof}
Use the usual exterior calculus on $R$. Its connectedness follows from the ordinary partial derivatives in characteristic zero, and its integrability from the complementary exterior basis pairings; see also \cite[Proposition 3.1 and Corollary 3.2]{BrzezinskiLomp2018} for tensor products of integrable calculi. Each $\sigma_i$ extends by $s_i(dt)=M_i\,dt$, and the matrix identities show that the extensions commute with one another and with $d_R$. Apply Theorem \ref{explicit-multivariable} with $t_i=0$. The subspace $\Bbbk+\sum_a\Bbbk t_a$ is invariant, so Lemma \ref{growth} gives $\operatorname{GKdim}(A)=m+n$. The coefficient volume satisfies $s_i(dt_1\wedge\cdots\wedge dt_m)=\det(M_i)dt_1\wedge\cdots\wedge dt_m$. Moving $r$ and $x_i$ past the ordered volume gives \eqref{affine-volume}; each earlier $dx_j$ contributes $q_{ji}$, and each later one contributes $q_{ij}^{-1}$.
\end{proof}

\begin{remark}\label{polynomial-comparison}
For $m=1$, write $\sigma_i(t)=a_it+b_i$, with $a_i\neq0$. The compatibility condition becomes
$$
(a_i-1)b_j=(a_j-1)b_i\qquad(i<j).
$$
Thus the corollary gives a direct criterion for the endomorphism-type subfamilies over $\Bbbk[t]$ considered in \cite[Section 3]{RubianoReyes2024DSSPBWKt}. For $m=2$, it supplies the corresponding commuting affine subfamilies of \cite[Section 4]{RubianoReyes2024DSSPBWKt}. The same argument works for arbitrary $m$, but does not assert that all polynomial automorphisms or all the derivation terms in that work satisfy our hypotheses. For one adjoined variable and zero derivation, the underlying construction is the one in \cite[Theorem 4.1]{BrzezinskiLomp2018}.
\end{remark}

\begin{example}\label{shift-difference}
For $R=\Bbbk[t_1,\ldots,t_m]$, let $\sigma_i(t_j)=t_j+\delta_{ij}$, where $\delta_{ij}$ is the Kronecker symbol, and take $q_{ij}=1$. Corollary \ref{affine-polynomial-base} proves differential smoothness of the algebra of commuting partial shift operators,
$$
E_it_j=(t_j+\delta_{ij})E_i,\qquad E_iE_j=E_jE_i.
$$
Putting $\Delta_i=E_i-1$ gives the isomorphic presentation
$$
\Delta_it_j=(t_j+\delta_{ij})\Delta_i+\delta_{ij} \quad {\rm and} \quad \Delta_i\Delta_j=\Delta_j\Delta_i.
$$
These shift and difference examples also occur in \cite{RubianoReyes2025BAG}. The displayed change of generators transports the calculus and its volume form, so both conclusions follow from the same lifting. In particular, their differential dimension is $2m$.
\end{example}

\begin{corollary}\label{commuting-vector-fields}
Let $R=\Bbbk[t_1,\ldots,t_m]$ and let $\delta_1,\ldots,\delta_n$ be commuting polynomial derivations. The algebra defined by relations 
$$
x_ir-rx_i = \delta_i(r) \quad {\rm and} \quad x_ix_j = x_jx_i
$$
is differentially smooth of dimension $m+n$.
\end{corollary}

\begin{proof}
Each derivation extends to the usual exterior calculus by setting 
$$
\widetilde\delta_i(r) = \delta_i(r) \quad {\rm and} \quad \widetilde\delta_i(dr)=d_R\delta_i(r),
$$
and the degree-zero Leibniz rule. To see that it is well defined, apply $\widetilde\delta_i$ to $r\,ds-ds\,r$: the result vanishes because the coefficient algebra and its one-forms commute. The exterior relations are preserved by the same rule. Its commutator with $d_R$ vanishes on $R$ and $d_RR$, hence everywhere. Moreover, $[\widetilde\delta_i,\widetilde\delta_j]$ is the extension of $[\delta_i,\delta_j]$, so the extensions commute. Apply Theorem \ref{explicit-multivariable} with $s_i=\operatorname{id}$ and $q_{ij}=1$. The growth condition is automatic because the coefficient automorphisms are identities.
\end{proof}

\begin{example}\label{separated-polynomial-derivations}
Taking $n=m$ and $\delta_i = p_i(t_i)\partial/\partial t_i$, for arbitrary $p_i\in\Bbbk[t_i]$, gives
$$
[x_i,t_j]=\delta_{ij}p_i(t_i),\qquad [x_i,x_j]=[t_i,t_j]=0.
$$
Here $[x_i,dt_j]=\delta_{ij}p_i'(t_i)dt_i$. With the volume ordered as in Corollary \ref{affine-polynomial-base},
$$
\nu_A(t_i)=t_i,\qquad \nu_A(x_i)=x_i+p_i'(t_i).
$$
These formulas follow by moving $x_i$ through the coefficient volume and then through the $dx_j$. For $p_i=1$ this is the Weyl algebra $A_m(\Bbbk)$; the case $m=1$ recovers Example \ref{polynomial-ore}. The Weyl and polynomial examples are also discussed in \cite{Brzezinski2015,RubianoReyes2025BAG}. More generally, their tensor-product interpretation is consistent with \cite[Corollary 3.2]{BrzezinskiLomp2018}; the present proof constructs the transfer over the whole polynomial coefficient algebra at once.
\end{example}

\begin{corollary}\label{constant-commutators}
Let $(\lambda_{ij})$ be any skew-symmetric scalar matrix. The algebra
$$
A = \Bbbk\{x_1, \dotsc, x_n\} / 
\langle x_ix_j-x_jx_i-\lambda_{ij}\mid 1\leq i,j\leq n\rangle
$$
is differentially smooth of dimension $n$, with central integrating volume form $dx_1\wedge\cdots\wedge dx_n$.
\end{corollary}

\begin{proof}
Take $R=\Bbbk$, the abelian Lie algebra $\Bbbk^n$, the zero pre-Lie product and the cocycle $c(X_i,X_j)=\lambda_{ij}$ in Theorem \ref{Tprelie-lifting}. The cocycle condition is automatic. The volume automorphism is the identity. This is a specified constant-term subfamily of the bi-quadratic algebras studied in \cite{RubianoReyes2024DSBiquadraticAlgebras,RubianoReyes2025BAG}; its differential smoothness is recovered here, not claimed as a new example.
\end{proof}

\begin{corollary}\label{diffusion-equal-rates}
Fix $g\in\Bbbk^\times$ and $a_1,\ldots,a_n\in\Bbbk$. The algebra with relations
$$
g(D_iD_j-D_jD_i)=a_jD_i-a_iD_j\qquad(i<j)
$$
is differentially smooth of dimension $n$. It admits a calculus with
$$
D_i\,dD_j-dD_j\,D_i=g^{-1}a_j\,dD_i,
$$
anticommuting basic one-forms, and integrating volume form $W=dD_1\wedge\cdots\wedge dD_n$. Its volume automorphism is $\nu_A(D_i) = D_i+g^{-1}a_i$. 
\end{corollary}

\begin{proof}
Let $\lambda$ be the linear functional on the vector space with basis $X_1,\ldots,X_n$ given by $\lambda(X_i)=g^{-1}a_i$, and define $X\circ Y=\lambda(Y)X$. This product is associative, since $(X\circ Y)\circ Z=\lambda(Y)\lambda(Z)X=X\circ(Y\circ Z)$, and hence pre-Lie. Its commutator is $[X_i,X_j]=g^{-1}(a_jX_i-a_iX_j)$. Theorem \ref{Tprelie-lifting} with $R=\Bbbk$ and $c=0$ proves the assertion. The trace of the rank-one map $L_{X_i}(Y)=\lambda(Y)X_i$ is $\lambda(X_i)$, giving the formula for $\nu_A$.
\end{proof}

In the notation of Example \ref{ExamplesSPBWextensionsDS}, these are the diffusion relations with equal nonzero rates $g_{ij}=g_{ji}=g$. For $n\geq3$, over $\mathbb C$, with $g$ real and nonzero and all $a_i\neq0$, they include the family $A_I$ in \cite[Section 2 and Theorem 4.1(i)]{RubianoReyes2025DIF}; its differential smoothness is also covered there. The corollary provides a direct construction, usually non-diagonal, through an associative product. The specialization $n=3$ connects with \cite{ReyesSarmiento2022}. No assertion is made here about diffusion families whose reverse quadratic coefficient vanishes or whose parameters do not have this form.

The affine, constant-commutator and diffusion consequences show how the transfer results interact with the earlier family-by-family constructions. In the bi-quadratic setting, Corollary \ref{matrix-criterion} also allows linear terms involving generators different from the pair on the left. Their admissibility is controlled by the pre-Lie matrix identities, not merely by the positions of nonzero coefficients. For double Ore extensions, the results of \cite{RubianoReyes2024DSDoubleOreExtensions} concern a related but different class: an application of the present theorem still requires an SPBW presentation and a differential PBW model of the stated kind. Being a double Ore extension alone is not one of our hypotheses.

\subsection{On the hypotheses of the lifting theorem}\label{hypotheses}

The preceding results give sufficient conditions, not a characterization of differential smoothness for arbitrary SPBW extensions. We conclude this section by explaining several distinctions relevant to their application.

First, the differential PBW condition in Theorem \ref{filtered-lifting} is a condition on the whole algebra of forms. The PBW basis of $A$ only establishes degree-zero normal forms. In a presentation approach, the additional relations involving $dx_i$ must be preserved by the differential and must have the claimed normal forms; reduction methods such as the Diamond Lemma \cite{Bergman1978} can be used for this purpose when a terminating reduction system is available. The Ore and smash-product constructions above supply these normal forms directly. Thus differential smoothness of $\operatorname{gr}A$ by itself is not a substitute for the hypothesis on $\operatorname{gr}E$.

Second, the extensions of the structural maps to $\Omega R$ are substantive assumptions. For example, let $R=\Bbbk[t]$ with its ordinary calculus and consider $\sigma(t)=qt$, $\delta(t)=1$, where $q\neq1$. Commutation with $d_R$ would force $s(dt)=q\,dt$ and $t_\delta(dt)=0$. But an $s$-derivation with these assignments would satisfy
$$
t_\delta(t\,dt-dt\,t)=(1-q)dt\neq0.
$$
It therefore does not descend to this coefficient calculus, so Theorem \ref{mixed-ore} cannot be applied to these data. This excludes that choice of lifting, not differential smoothness of the algebra under a different calculus.

Third, connectedness and growth are separate parts of the argument. The scalar field used in $\ker d_R=\Bbbk$ is fixed throughout. In particular, declaring $d$ to vanish on all of $R$ cannot give a connected calculus over $\Bbbk$ unless $R=\Bbbk$. This is why our construction retains the coefficient differential and adds $n$ to the differential dimension $m$, rather than constructing a calculus only in the adjoined variables. The growth lemma supplies the corresponding equality of Gelfand--Kirillov dimensions under its own hypotheses. Likewise, the use of characteristic zero in the connectedness proof is essential for the stated model: in characteristic $p>0$, the ordinary derivative annihilates $y^p$.

Finally, a free right module of one-forms need not have a diagonal left action. In Example \ref{heisenberg-lifting}, $dz = x\,dy - dy \,x$, while $dx, dy, dz$ are right-linearly independent and their product is nonzero. Thus generation as a bimodule cannot be substituted for right-module rank. The Heisenberg algebra itself is an iterated Ore extension; this example distinguishes the calculus from diagonal constructions, and is not used to claim otherwise. The Lie-action theorem does not assume a triangular ordering of the Lie brackets. Its assumption is the existence of a compatible pre-Lie product, whose role in bicovariant calculi on enveloping algebras was established in \cite[Proposition 4.4]{MajidTao2016}.

\section{Future work}\label{Futurework}

The results above suggest several questions. Theorem \ref{filtered-lifting} treats scalar leading coefficients $q_{ij}$ and commuting differential extensions of the coefficient automorphisms. A first direction is to allow invertible leading coefficients in $R$, together with the nontrivial compatibility relations among the corresponding differential automorphisms. In that situation the differential of a leading coefficient contributes additional terms, so both the graded model and its volume form require a separate construction. The existence of an algebraic PBW basis should not be used in place of this differential compatibility.

A second question concerns the finite projectivity assumptions. Lemma \ref{filtered-dual} explains their use in lifting right duals. It would be useful to determine how far this comparison can be extended beyond modules induced from finitely generated projective coefficient modules. Any such extension must retain the exhaustiveness of the \texttt{Hom}  filtration and the lifting of homogeneous maps; these are precisely the points needed by the integrability argument. For a concrete presentation, another direction is to organize the differential PBW verification through terminating reduction systems, following the Diamond Lemma \cite{Bergman1978}.

Finally, one may ask which further examples from the studies of bi-quadratic and diffusion algebras \cite{RubianoReyes2024DSBiquadraticAlgebras,RubianoReyes2025BAG,RubianoReyes2025DIF} admit the differential models considered here. Related questions arise for double Ore extensions \cite{RubianoReyes2024DSDoubleOreExtensions}, certain Artin--Schelter regular algebras \cite{Rubiano2026}, graded skew Clifford algebras \cite{RubianoClifford2025}, and Sklyanin algebras \cite{HerreraHigueraRubiano2025}. These works provide further families for comparison, but the present results do not assert a transfer statement for all of them. In particular, an SPBW presentation, a compatible coefficient calculus and a differential PBW model must first be established. The non-diagonal calculus in Example \ref{heisenberg-lifting} also suggests studying broader matrix-valued left actions, rather than restricting a priori to a separate automorphism for each basic one-form.

\section{Declarations}

The authors have no conflict of interest to disclose.

\end{document}